\documentclass{amsart}[12pt]

\usepackage{amsfonts,amssymb,amsmath,amsthm}
\usepackage{amsaddr}

\usepackage{graphicx}
\usepackage{epstopdf}
\usepackage{caption}
\usepackage{subcaption}
\usepackage{color}
\usepackage{marginnote}
\usepackage{float}
\usepackage{mathtools}
\usepackage[pdfpagelabels]{hyperref}

\newtheorem{thm}{Theorem}[section]
\newtheorem{defi}{Definition}[section]

\newtheorem{lem}{Lemma}[section]
\newtheorem{cor}{Corollary}[section]
\newtheorem{rem}{Remark}[section]

\newcommand{\beg}{\begin}
\newcommand{\bea}{\beg{eqnarray}}
\newcommand{\eea}{\end{eqnarray}}

\newcommand{\Sp}{\mathrm{Sp}}

\newcommand{\ga}{\gamma}

\newcommand{\vr}{\varrho}

\begin{document}

\title[Morse Index Theorems for Sturm-Liouville Operators]{Morse Index Theorems for Sturm-Liouville Operators on the Real Line and Half-Lines}

\author{Yuwei Ou,\ \ Chang Zhang}
\address{School of Mathematics, Shandong University, Jinan, Shandong, China}
\email{ywou@sdu.edu.cn;\ \ 202211821@mail.sdu.edu.cn}



\date{}

\begin{abstract}
 In this paper, we establish Morse index theorems for Sturm–Liouville operators on the real line and half-lines, relating the Morse index, the asymptotic Morse index and the asymptotic Maslov index. The main results are obtained by a perturbation argument and the properties of the Maslov index.
\end{abstract}

\maketitle

\bigskip


\bigskip


\section{Introduction and main results}

The classical Morse index theorem establishes a connection between the Morse index and the number of conjugate points in fixed-endpoint variational problems (see \cite{Dui76, HWY2020morse}). Morse index theory has also been developed on unbounded intervals (see \cite{BHPT20, CH07, HP17} and references therein). Chen and Hu \cite{CH07} introduced the Maslov index and the relative Morse index for homoclinic orbits of Hamiltonian systems and proved that they coincide.
Hu and Portaluri \cite{HP17} established spectral flow formulas for heteroclinic, homoclinic and halfclinic orbits of Hamiltonian systems. Barutello et al. \cite{BHPT20} proved an index theorem for singular Lagrangian systems on the half-line.

Recently, Hu, Portaluri, Wu and Xing \cite{2026morseindextheoremheteroclinic}
established Morse index theorems for heteroclinic, homoclinic and halfclinic orbits of Lagrangian systems. Yang and Xing \cite{YX25} obtained a Morse index theorem for Sturm--Liouville operators on the real line.
In this paper, we study the relationship between the Morse index, the asymptotic Morse index and the
asymptotic Maslov index on the real line and half-lines.

In this paper, we consider the following Sturm-Liouville operator,
\begin{equation} \label{opA}
(\mathcal{A}w)(\tau)
:=
-\frac{d}{d\tau}
\bigl(P(\tau)\dot{w}(\tau)+Q(\tau)w(\tau)\bigr)
+Q(\tau)^{T}\dot{w}(\tau)+R(\tau)w(
\tau
),
\qquad \tau\in \mathcal{I}.
\end{equation}
where $P, Q, R : \mathcal{I} \to \mathbb{R}^{n \times n}$ are continuously differentiable matrix-valued functions satisfying $P = P^T$ and $R = R^T$. The interval $\mathcal{I}$ is either the whole line $\mathbb{R}=(-\infty,+\infty)$, the future half-line $\mathbb{R}^+ = [0, +\infty)$, or the past half-line $\mathbb{R}^- = (-\infty, 0]$. Let
\begin{equation}\label{z}
z(\tau)
=
\begin{pmatrix}
P(\tau)\dot{w}(\tau)+Q(\tau)w(\tau)\\
w(\tau)
\end{pmatrix}.
\end{equation}
Then \eqref{opA} corresponds to the Hamiltonian system
\[
\dot{z}=JB(\tau)z,
\;
B(\tau):=
\begin{pmatrix}
P^{-1}(\tau) & -P^{-1}(\tau)Q(\tau)\\
-Q(\tau)^{T}P^{-1}(\tau)
&
Q(\tau)^{T}P^{-1}(\tau)Q(\tau)-R(\tau)
\end{pmatrix}.
\]
We impose the following condition:

\medskip
\noindent
\textbf{(L1):}
\(P(\tau),Q(\tau),R(\tau)\) converge as \(\tau\to\pm\infty\) to the matrices
\(P_{\pm},Q_{\pm},R_{\pm}\), respectively, and there exist constants
\(C_{1},C_{2},C_{3}, C_{4}>0\) such that
\[
P(\tau)\geq C_{1}I,
\quad
\|Q(\tau)\|\leq C_{2},
\quad
\|R(\tau)\|\leq C_{3},
\quad
\|\dot{P}(\tau)\|+\|\dot{Q}(\tau)\|\le C_4,
\quad
\forall \tau\in \mathcal{I}.
\]
\medskip
\noindent
\textbf{(H1):}
The limit matrices \(JB(-\infty)\) and \(JB(+\infty)\) are hyperbolic
(their spectra avoid the imaginary axis).

\medskip
\noindent
\textbf{(H2):}
The matrices
\[
\begin{pmatrix}
P_{+} & Q_{+}\\
Q_{+}^{T}
&
R_{+}
\end{pmatrix}\;\text{and}\;
\begin{pmatrix}
P_{-} & Q_{-}\\
Q_{-}^{T}
&
R_{-}
\end{pmatrix}\;\text{are positive definite.}
\]
One can see that condition \textbf{(H2)} implies \textbf{(H1)}.

\medskip
\noindent
Now, set
\[
E:=W^{2,2}(\mathbb{R},\mathbb{R}^{n}),\;
E_{L_{0}}^{\pm}
:=
\left\{
w\in W^{2,2}(\mathbb{R}^{\pm},\mathbb{R}^{n})
\;\middle|\;
z(0)\in L_{0}
\right\},
\]
where $L_{0}\in\Lambda(n)$. Define
\[
\mathcal{A}:=\left.\mathcal{A}\right|_{E},
\qquad
\mathcal{A}_{L_{0}}^{\pm}
:=
\left.\mathcal{A}\right|_{E_{L_{0}}^{\pm}},
\]
then under condition $(L_{1})$, the operators \(\mathcal{A}\), \(\mathcal{A}_{L_{0}}^{\pm}\) are self-adjoint operators and we denote by
\[
m(\mathcal{A}),\;\text{and}\; m(\mathcal{A}_{L_{0}}^{\pm}),
\]
its \textbf{Morse index}, namely, the dimension of the maximal subspace
of \(E\) and \(E_{_{L_{0}}}^{\pm}\) on which the quadratic form associated with $\mathcal{A}$ and $\mathcal{A}_{L_{0}}^{\pm}$ are negative definite, respectively. Also, $\nu(\mathcal{A})$ and
$\nu(\mathcal{A}^{\pm}_{L_{0}})$ denote $\dim \ker(\mathcal{A})$ and $\dim\ker(\mathcal{A}^{\pm}_{L_{0}})$, respectively.

We will see that the Morse indices are related to the geometric indices of the corresponding linear Hamiltonian system. Let \(\gamma(\tau,\tau_1)\) be the fundamental solution of
\begin{equation}\label{lins}
  \begin{cases}
\dot{\gamma}(\tau,\tau_1)
= JB(\tau)\gamma(\tau,\tau_1)
\\
\gamma(\tau_1,\tau_1)=I,
\end{cases}  \qquad J=\begin{pmatrix}
0 & -I_n\\
I_n & 0
\end{pmatrix}
\end{equation}

\begin{defi}
At each moment \(\tau\in\mathbb{R}\), we define the
\textbf{stable subspace} \(V^{s}(\tau)\) and the
\textbf{unstable subspace} \(V^{u}(\tau)\) associated with the linear
system \eqref{lins} by
\begin{equation*}
\begin{aligned}
V^{s}(\tau)
=
\left\{
v\in\mathbb{R}^{2n}
\;\middle|\;
\lim_{\sigma\to+\infty}\gamma(\sigma,\tau)v=0
\right\},
V^{u}(\tau)
=
\left\{
v\in\mathbb{R}^{2n}
\;\middle|\;
\lim_{\sigma\to-\infty}\gamma(\sigma,\tau)v=0
\right\}.
\end{aligned}
\end{equation*}
\end{defi}

Now, we consider the asymptotic Morse index and the asymptotic Maslov index which are introduced by Hu-Ou-Yu in \cite{HOY21}.
Let $z(\tau)$ be given by (\ref{z}), we
consider the space
\[ E[a,b]:=\left\{w\in W^{2,2}([a,b],\mathbb{R}^{n})\;\middle|\;z(a)\in V_{d},\;z(b)\in V_{d}\right\}
\] and the Morse index
\[
m(\mathcal{A}[a,b]):=m(\left.\mathcal{A}\right|_{E[a,b]}).
\]
where $V_d=\mathbb{R}^n\times\{0\}$ be the Dirichlet Lagrangian subspace. 
\begin{defi}
    Let $\{\tau_{k}^{\pm}\}_{k\in\mathbb{Z}^{+}}$ be two sequences of times satisfying $-\infty<\tau_{k}^{-}<\tau_{k}^{+}<+\infty$ and $\lim_{k\rightarrow+\infty}\tau_{k}^{\pm}=\pm\infty$. We define the \textbf{asymptotic Morse index} of $\mathcal{A}$ as
    \[\mathcal{M}_{\infty}(\mathcal{A})=\lim_{k\rightarrow+\infty}m(\mathcal{A}[\tau_{k}^{-},\tau_{k}^{+}]),\]
\[\mathcal{M}_{+\infty}(\mathcal{A})=\lim_{k\rightarrow+\infty}m(\mathcal{A}[0,\tau_{k}^{+}]),\;\;
\mathcal{M}_{-\infty}(\mathcal{A})=\lim_{k\rightarrow+\infty}m(\mathcal{A}[\tau_{k}^{-},0]).\]
\end{defi}
\begin{rem}\label{independent}
Because of the monotone property (see \cite{HWY2020morse})
\[
m(\mathcal{A}[a,b])\leq m(\mathcal{A}[a^{*},b^{*}]),\;
\text{for}\; a^{*}\leq a\leq b\leq b^{*},
\]
then $\mathcal{M}_{\infty}(\mathcal{A}), \mathcal{M}_{+\infty}(\mathcal{A})$ and $\mathcal{M}_{-\infty}(\mathcal{A})$ are well-defined and independent of the choice of the sequences $\{\tau_{k}^{\pm}\}_{k\in\mathbb{Z}^{+}}$.
\end{rem}
Under $(L1)$ and $(H1)$, since $B(\tau)|_{V_d} > 0$, all crossings of $V^u(\tau)$ with $V_d$ are positive and isolated. Consequently, the limit
\[
\lim_{\hat{\tau} \to -\infty} \mu(V_d, V^u(\tau); [\hat{\tau}, -\hat{\tau}])
\]
exists, with $+\infty$ allowed. Here, $\mu$ denotes the Maslov index(See Appendix A). Therefore, in \cite{HOY21}, Hu-Ou-Yu introduce the following \textbf{asymptotic Maslov indices}.


\begin{defi}\label{asym-Maslov} For $\hat \tau <0$, the asymptotic Maslov index is defined by 
    \begin{align*}
    &\mu_{\infty}(B) :=\lim_{\hat\tau \to -\infty} \mu(V_d,V^u(\tau);\tau\in [\hat\tau,-\hat\tau])
    =\lim_{\hat\tau \to -\infty}\sum_{\tau\in [\hat\tau,-\hat\tau)}\dim V_{d}\cap V^{u}(\tau),\\
    &\mu_{+\infty}(B):=\lim_{\hat\tau \to -\infty} \mu(V^s(\tau),V_d;\tau\in [0,-\hat\tau])
    =-\lim_{\hat\tau \to -\infty}\sum_{\tau\in (0,-\hat\tau]}\dim V_{d}\cap V^{s}(\tau),\\
     &\mu_{-\infty}(B):=\lim_{\hat\tau \to -\infty} \mu(V_d,V^u(\tau);\tau\in [\hat\tau,0])
    =\lim_{\hat\tau \to -\infty}\sum_{\tau\in [\hat\tau,0)}\dim V_{d}\cap V^{u}(\tau).
    \end{align*}
which is independent of the choice of $\hat\tau$.
\end{defi}


In \cite[Theorem 1.2]{YX25}, Yang and Xing proved that under $(L1)$ and $(H2)$,
\[
m(\mathcal{A})=\mu_\infty(B)<+\infty.
\]
Note that $(H2)$ implies $(H1)$. We prove that the above index formula still holds under $(L1)$ and $(H1)$ by a different argument. We also relate the Morse index to the asymptotic Morse index without $(H1)$. Our main results are as follows.

\begin{thm}\label{index thm 1}Under $(L1)$ and $(H1)$, we have
\[
m(\mathcal{A})=\mathcal{M}_{\infty}(\mathcal{A})=\mu_{\infty}(B)<+\infty.
\]  
Moreover, under condition $(L1)$, if $m(\mathcal{A})<+\infty$, we have
    \[
    m(\mathcal{A})=\mathcal{M}_{\infty}(\mathcal{A})
\]
\end{thm}
We next consider the half-line case with general Lagrangian boundary conditions.
\begin{thm}\label{index thm 2}Under $(L1)$ and $(H1)$, we have   
\begin{align*}
   (future)\qquad  m(\mathcal{A}_{L_0}^+)&=\mathcal{M}_{+\infty}(\mathcal{A})+\iota(V_d,L_0;V^s(0))<+\infty,
\end{align*}
\begin{align*}
(past)\qquad  m(\mathcal{A}_{L_0}^-)&=\mathcal{M}_{-\infty}(\mathcal{A})+\iota(V^u(0),L_0;V_d)<+\infty.
\end{align*} 
Moreover, under condition $(L1)$, if $m(\mathcal{A}_{V_{d}}^{\pm})<+\infty$, we have
\begin{align*}
m(\mathcal{A}_{V_{d}}^{\pm})&=\mathcal{M}_{\pm\infty}(\mathcal{A}).
\end{align*}
where $\iota(\cdot,\cdot,\cdot)$ denotes the triple index (See Appendix A.4).
\end{thm}
\begin{rem}
    In \cite{HAWindextheorysingularlagrangian}, Hu, Portaluri and Wu analyze the singular Lagrangian system and also obtain index formula for half-line in Theorem \ref{index thm 2}. Their method is based on the spectral flow and a detailed analysis of the operators $\mathcal{A}_{L_{0}}^{\pm}$. Here, for the half-line case, we use the idea of perturbation to give another proof. 
\end{rem}

\section{Proof of the Morse Index Theorem } \label{pf morse index}
\subsection{Preliminary results}
In this subsection, we first recall the limiting behavior of the stable and
unstable subspaces and related results that will be used in the proofs of our main theorems

Let
\(\mathcal{G}(\mathbb{R}^{2n})\) be the Grassmannian of
\(\mathbb{R}^{2n}\), i.e., the set of all closed linear subspaces of
\(\mathbb{R}^{2n}\). To study the limiting behavior of the stable and unstable subspaces, we equip the space $\mathcal{G}(\mathbb{R}^{2n})$ with the gap metric
\[
\operatorname{dist}(W_1, W_2) := \| P_{W_1} - P_{W_2} \|, \quad \text{for any }
W_{1},W_{2}\in\mathcal{G}(\mathbb{R}^{2n}),
\]
where $P_W$ denotes the orthogonal projection onto $W$. 

\begin{defi}
Given an arbitrary hyperbolic matrix \(A\), we define \(V^{+}(A)\)
and \(V^{-}(A)\) as the invariant linear subspaces corresponding to
the eigenvalues with positive and negative real parts, respectively.
\end{defi}
The next result gives the limits of the linear subspaces introduced above.
\begin{thm}(\cite[Theorem 2.1]{abbondandolo2003ordinary}.) \label{lim0}
Denote $V^{-}\bigl(JB(\pm\infty)\bigr)$ and $V^{+}\bigl(JB(\pm\infty)\bigr)$ by $V^{s}(\pm\infty)$ and $V^{u}(\pm\infty)$, respectively. Then, under condition $(H1)$, we have
\begin{enumerate}
\item[\textup{(a)}]
Let \(W\) be an $n$-dimensional linear subspace satisfying
$ W\pitchfork V^{s}(\tau_{1})$ for some \(\tau_{1}\), then
\[
\lim_{\tau\to+\infty}V^{s}(\tau)
=
V^{s}(+\infty),
\quad
\lim_{\tau\to+\infty}
\gamma(\tau,\tau_{1})W =
V^{u}(+\infty).
\]
\item[\textup{(b)}]
Let
\(W\) be an $n$-dimensional linear subspace satisfying
$W\pitchfork V^{u}(\tau_{1})$ for some \(\tau_{1}\), then
\[
\lim_{\tau\to-\infty}V^{u}(\tau)
= V^{u}(-\infty),
\quad
\lim_{\tau\to-\infty}
\gamma(\tau,\tau_{1})W = V^{s}(-\infty).
\]
\end{enumerate}
\end{thm}
Under $(L1)$ and $(H1)$, the limiting stable and unstable subspaces are transversal to $V_d$ (see \cite[Lemma C.6]{2026morseindextheoremheteroclinic}).

\begin{rem}\label{asym-Maslov-rem}
When $V^{s}(0)\pitchfork V^{u}(0)$, Theorem \ref{lim0} tells us that $\lim_{\tau\to\pm\infty}V^{u}(\tau)=V^u(\pm\infty)\pitchfork V_{d}$, one can check that the index $\mu_{\infty}(B)$ is the same as that for the Maslov index $\mu(V_{d}, V^{u}(\tau); \mathbb R)$ which is defined on unbounded intervals via compactification (see Appendix A.2).  However, when $V^{s}(0)\pitchfork V^{u}(0)$ does not hold, while 
$\mu(V_{d}, V^{u}(\tau); \mathbb R)$ may not be well-defined, $\mu_{\infty}(B)$ still makes sense. Similarly, when
$V^{s}(+\infty)\pitchfork V_{d}$, $V^{u}(-\infty)\pitchfork V_{d}$, we also have $\mu_{+\infty}(B)=\mu(V^s(\tau),V_d;\mathbb R^{+})$ and $\mu_{-\infty}(B)=\mu(V_d,V^u(\tau);\mathbb R^{-})$.
\end{rem}

We now recall the following Morse index formulas established by Hu, Portaluri, Wu and Xing \cite{2026morseindextheoremheteroclinic}.

\begin{thm}(\cite[Theorem 1 and Theorem 2]{2026morseindextheoremheteroclinic})\label{H-P-W-X-25}
Under $(L1)$ and $(H1)$, we have the following:
\begin{itemize}
  \item On the whole real line,
\[
m(\mathcal{A})=\mu\bigl(V^{s}(-\tau),
V^{u}(\tau);
\mathbb{R}^{-}
\bigr)+\iota(V^{u}(-\infty),V^{s}(+\infty);V_{d})<+\infty,
\]
\[
\nu(\mathcal{A})=\dim\bigl(V^{u}(0)\cap V^{s}(0)\bigr).
\]
  \item On the future half-line,
    \[
m(\mathcal{A}^{+}_{L_{0}})=-\mu\bigl(
V^{s}(\tau),L_{0};
\mathbb{R}^{+}
\bigr)+\iota(V_d,L_0;V^s(+\infty))<+\infty;
\]
\[
\nu(\mathcal{A}^{+}_{L_{0}})=\dim\bigl(L_{0}\cap V^{s}(0)\bigr).
\]
  \item On the past half-line,
  \[
m(\mathcal{A}^{-}_{L_{0}})=\mu\bigl(L_{0},
V^{u}(\tau);
\mathbb{R}^{-}
\bigr)+\iota(V^{u}(-\infty),L_0;V_{d})<+\infty;
\]
\[
\nu(\mathcal{A}^{-}_{L_{0}})=\dim\bigl(L_{0}\cap V^{u}(0)\bigr).
\]
\end{itemize}
where $\mu$ denotes the Maslov index on unbounded intervals defined via compactification and $\iota(\cdot,\cdot,\cdot)$ denotes the triple index (See Appendix A.4).
\end{thm}

The following result relates the Fredholm property of the Sturm--Liouville operators to hyperbolicity at infinity.

\begin{thm}(\cite[Lemma 2.1 and 2.2]{2026morseindextheoremheteroclinic})\label{fredholm}
$\mathcal{A}:=\left.\mathcal{A}\right|_{E}$ is Fredholm if and only if \(JB(\pm\infty)\) is hyperbolic, $\mathcal{A}_{L_{0}}^{+}(\mathcal{A}_{L_{0}}^{-})$ are Fredholm if and only if \(JB(+\infty)\)(\(JB(-\infty)\)) are hyperbolic, respectively.
\end{thm}
\begin{cor}(\cite[Corollary 2]{2026morseindextheoremheteroclinic})\label{H-P-W-X-25-cor2}
Assume $(L1)$ and $(H1)$, then
  \item on the future half-line,
    \[
m(\mathcal{A}^{+}_{L_{0}})-m(\mathcal{A}^{+}_{V_{d}})=\iota(V_d,L_0;V^s(0));
\]
  \item for a past half-line,
  \[
m(\mathcal{A}^{-}_{L_{0}})-m(\mathcal{A}^{-}_{V_{d}})=\iota(V^{u}(0),L_0;V_{d});
\]
\end{cor}
\begin{rem}
In the original statement of Corollary 2 in \cite{2026morseindextheoremheteroclinic}, they need condition $(L1)$ and $(H2)$. In fact, only $(L1)$ and $(H1)$ are needed for their proofs. The reasons are as follows, based on Theorem \ref{H-P-W-X-25}
\begin{align*}
m(\mathcal{A}^{+}_{L_{0}})-m(\mathcal{A}^{+}_{V_{d}})
&=-\mu\bigl(
V^{s}(\tau),L_{0};
\mathbb{R}^{+}
\bigr)+\iota(V_d,L_0;V^s(+\infty))+\mu\bigl(
V^{s}(\tau),V_{d};
\mathbb{R}^{+}
\bigr)\\
&=-s(V_{d},L_{0};V^{s}(0),V^{s}(+\infty))+\iota(V_d,L_0;V^s(+\infty))\\
&=\iota(V_d,L_0;V^s(0)).
\end{align*}
where $s(\cdot,\cdot,\cdot,\cdot)$ denotes the H\"ormander index and for Lagrangian subspaces $\lambda_1, \lambda_2$, $\kappa_1, \kappa_2 \in \Lambda(n)$, $s(\lambda_1, \lambda_2; \kappa_1, \kappa_2) = \iota(\lambda_1, \lambda_2; \kappa_2) - \iota(\lambda_1, \lambda_2; \kappa_1)$ (see Appendix \ref{A.3}).

Similarly, 
\[m(\mathcal{A}^{-}_{L_{0}})-m(\mathcal{A}^{-}_{V_{d}})=\iota(V^{u}(0),L_0;V_{d}).\]
\end{rem}
\subsection{Some lemmas for perturbed Hamiltonian systems} \label{Lemmas for perturbe}
We introduce the following perturbed linear Hamiltonian system of
(\ref{lins}),
\begin{equation}\label{pert-sys}
    \dot{\gamma_{\epsilon}}(\tau,\tau_{1})=J B_{\epsilon}(\tau)\gamma_{\epsilon}(\tau,\tau_{1}),\; \gamma_{\epsilon}(\tau_{1},\tau_{1})=I,
\end{equation}
where
\[\quad B_{\epsilon}(\tau):=
    \begin{pmatrix}
        P^{-1}(\tau) & -P^{-1}(\tau)Q(\tau) \\
        -Q(\tau)^{T}P^{-1}(\tau)& Q(\tau)^{T}P^{-1}(\tau)Q(\tau)-R_{\epsilon}(\tau)
    \end{pmatrix},
    \; R_{\epsilon}=R+\epsilon I ,
\]
and the associated Sturm--Liouville operator
\begin{equation} \label{opA2}
(\mathcal{A}_{\epsilon}w)(\tau)
:=
-\frac{d}{d\tau}
\bigl(P(\tau)\dot{w}(\tau)+Q(\tau)w(\tau)\bigr)
+Q(\tau)^{T}\dot{w}(\tau)+R_{\epsilon}(\tau)w(\tau),
\; \tau\in \mathcal{I}.
\end{equation}
Similarly, we denote $V^{-}\bigl(JB_{\epsilon}(\pm\infty)\bigr)$ and $V^{+}\bigl(JB_{\epsilon}(\pm\infty)\bigr)$ by $V^{s}_{\epsilon}(\pm\infty)$ and $V^{u}_{\epsilon}(\pm\infty)$, respectively. For $\epsilon=0$,
$V^{s}_{\epsilon}(\pm\infty)$ and $V^{u}_{\epsilon}(\pm\infty)$
are denoted simply by $V^{s}(\pm\infty)$ and $V^{u}(\pm\infty)$, respectively. Also, $\mathcal{A}_{\epsilon,L_{0}}^{\pm}$ denotes
the operator $\mathcal{A}_{\epsilon}$ with domain $E_{L_{0}}^{\pm}$. Then, we have the following useful lemmas.
\begin{lem}(\cite{HS09})\label{Morse-Maslov}
    We have the following relation
    \[
    m(\mathcal{A}_{\epsilon}[a,b])=\mu(V_{d},\gamma_{\epsilon}(\tau,a)V_{d};\tau\in[a,b])-n.
    \]
Therefore,
\begin{align*}
\mathcal{M}_{\infty}(\mathcal{A}_{\epsilon})&=\lim_{\hat{\tau}\to-\infty}
\mu(V_{d},\gamma_{\epsilon}(\tau,\hat{\tau})V_{d};[\hat{\tau},-\hat{\tau}])-n,\\
\mathcal{M}_{+\infty}(\mathcal{A}_{\epsilon})&=\lim_{\hat{\tau}\to-\infty}
\mu(V_{d},\gamma_{\epsilon}(\tau,0)V_{d};[0,-\hat{\tau}])-n,\\
\mathcal{M}_{-\infty}(\mathcal{A}_{\epsilon})&=\lim_{\hat{\tau}\to-\infty}
\mu(V_{d},\gamma_{\epsilon}(\tau,\hat{\tau})V_{d};[\hat{\tau},0])-n.
\end{align*}
\end{lem}
\begin{lem}(\cite[Lemma C.3 and C.6]{2026morseindextheoremheteroclinic})\label{Lem-HPWQ}
Under $(L1)$ and $(H1)$, for any $\epsilon\geq0$, $JB_\epsilon(\pm\infty)$ is hyperbolic and \[V_{\epsilon}^{u}(\pm\infty) \pitchfork V_d,\; V_{\epsilon}^{s}(\pm\infty) \pitchfork V_d,\; V_{\epsilon}^{s}(\pm\infty) \pitchfork V_{\epsilon}^{u}(\pm\infty).\]
\end{lem}
\begin{lem}\label{trasv}
Under $(L1)$ and $(H1)$, for any $\epsilon\geq0$, we have 
\[
\lim_{\tau\to-\infty}V^{u}_{\epsilon}(\tau)=V_{\epsilon}^{u}(-\infty),\;\lim_{\tau\to+\infty}V^{s}_{\epsilon}(\tau)=V_{\epsilon}^{s}(+\infty).
\]
Moreover, for any $L_{0}\in \Lambda(n)$, there exists an $\hat{\epsilon}>0$ such that for any $\epsilon\in(0,\hat{\epsilon})$,
\[
V^{s}_{\epsilon}(0)\pitchfork L_{0}, V^{u}_{\epsilon}(0)\pitchfork L_{0},\;\text{and}\; V_{\epsilon}^{u}(0)\pitchfork V_{\epsilon}^{s}(0).
\]
and
\begin{align*}
&\lim_{\tau\to+\infty}V^{u}_{\epsilon}(\tau)=V_{\epsilon}^{u}(+\infty),\;\lim_{\tau\to-\infty}V^{s}_{\epsilon}(\tau)=V_{\epsilon}^{s}(-\infty).
\end{align*}
\[
\lim_{\tau\to+\infty}\gamma_{\epsilon}(\tau,0)L_{0}=V^{u}_{\epsilon}(+\infty),\;
\lim_{\tau\to-\infty}\gamma_{\epsilon}(\tau,0)L_{0}=V^{s}_{\epsilon}(-\infty),\;
\]
\end{lem}
\begin{proof}
From Lemma \ref{Lem-HPWQ}, we know $JB_{\epsilon}(\pm\infty)$ is hyperbolic for all $\epsilon\geq0$, then Theorem \ref{lim0} implies $\lim_{\tau\to-\infty}V^{u}_{\epsilon}(\tau)=V_{\epsilon}^{u}(-\infty), \lim_{\tau\to+\infty}V^{s}_{\epsilon}(\tau)=V_{\epsilon}^{s}(+\infty)$. For  $V_{\epsilon}^{s}(0)\pitchfork L_{0}$, from 
Theorem \ref{H-P-W-X-25}, we know $V_{\epsilon}^{s}(0)\pitchfork L_{0}$ if and only if $\ker(\mathcal{A}_{\epsilon,L_{0}}^{+})={0}$. Since $\mathcal{A}_{0,L_{0}}^{+}$ is a self-adjoint Fredholm operator, $0$ does not belong to the essential spectrum of $\mathcal{A}_{0,L_{0}}^{+}$, hence by $A_{\epsilon,L_0}^{+}=A_{0,L_0}^{+}+\epsilon I$,
there must exist $\hat{\epsilon}>0$ such that for any $\epsilon\in(0,\hat{\epsilon})$,  $\ker(\mathcal{A}_{\epsilon,L_{0}}^{+})={0}$. This implies $V_{\epsilon}^{s}(0)\pitchfork L_{0}$ for any $\epsilon\in(0,\hat{\epsilon})$. This completes the proof of the transversality of $V_{\epsilon}^{s}(0)$ and $L_{0}$. 
The proofs of $V^{u}_{\epsilon}(0)\pitchfork L_{0}$ and $V_{\epsilon}^{u}(0)\pitchfork V_{\epsilon}^{s}(0)$ are similar, we omit the details. Furthermore, due to the transversality condition $V^{s}_{\epsilon}(0)\pitchfork L_{0}, V^{u}_{\epsilon}(0)\pitchfork L_{0}$ and $ V_{\epsilon}^{u}(0)\pitchfork V_{\epsilon}^{s}(0)$, and the fact $V_{\epsilon}^{s}(\tau)=\gamma_{\epsilon}(\tau,0)V_{\epsilon}^{s}(0), V_{\epsilon}^{u}(\tau)=\gamma_{\epsilon}(\tau,0)V_{\epsilon}^{u}(0)$, then the remaining equalities follow directly from Theorem \ref{lim0}.
\end{proof}
Based on Lemma \ref{trasv} and Lemma \ref{Lem-HPWQ}, after some calculations, we further obtain the following equalities of the triple and H\"{o}rmander index, a brief introduction of the
triple and H\"{o}rmander index is given in Appendix \ref{A.3}.
\begin{lem} \label{a1}
   Under $(L1)$ and $(H1)$, for any  $\epsilon\geq 0$, we have
\[ \iota(V_{\epsilon}^u(\pm\infty),V_{\epsilon}^s(\pm\infty),V_d)=0, \;
\iota(V_{\epsilon}^s(\pm\infty),V_{\epsilon}^u(\pm\infty),V_d)=n,
\]
\[
   s(V^{u}_{\epsilon}(\pm\infty),V_d,V_d,V^{s}_{\epsilon}(\pm\infty))=n,\;  s(V^{s}_{\epsilon}(\pm\infty),V_d,V_d,V^{u}_{\epsilon}(\pm\infty))=0.
\]
\end{lem}
\begin{proof}
From Lemma \ref{Lem-HPWQ}, we know $V_d \pitchfork V^{u}_{\epsilon}(\pm\infty),\;  V_d \pitchfork V^{s}_{\epsilon}(\pm\infty),\; V^{u}_{\epsilon}(\pm\infty)\pitchfork V^{s}_{\epsilon}(\pm\infty)$, then combine the properties of the 
H\"{o}rmander index, we have
\begin{align*}
    s(V^{u}_{\epsilon}(\pm\infty),V_d,V_d,V^{s}_{\epsilon}(\pm\infty)) &= -s(V^{u}_{\epsilon}(\pm\infty),V_d,V^{s}_{\epsilon}(\pm\infty),V_d)\\&=-(\iota(V^{u}_{\epsilon}(\pm\infty),V^{s}_{\epsilon}(\pm\infty),V_d)-\iota(V_d,V^{s}_{\epsilon}(\pm\infty),V_d)) \\&=\iota(V_d,V^{s}_{\epsilon}(\pm\infty),V_d)-\iota(V^{u}_{\epsilon}(\pm\infty),V^{s}_{\epsilon}(\pm\infty),V_d)
\end{align*}
Similarly,
\[
s(V^{s}_{\epsilon}(\pm\infty),V_d,V_d,V^{u}_{\epsilon}(\pm\infty))=\iota(V_d,V^{u}_{\epsilon}(\pm\infty),V_d)-\iota(V^{s}_{\epsilon}(\pm\infty),V^{u}_{\epsilon}(\pm\infty),V_d)
\]
From Appendix \ref{A.3}, we know that $\iota(\alpha,\beta,\alpha) = n-\dim(\alpha \cap \beta)$ for any $\alpha,\beta\in\Lambda(n)$, then 
\begin{equation}\label{trip1}
\iota(V_d,V_{\epsilon}^s(\pm\infty),V_d)=n,\;\iota(V_d,V_{\epsilon}^u(\pm\infty),V_d)=n. 
\end{equation}
Next, we have
\begin{align*}
\iota(V_{\epsilon}^u(\pm\infty),V_{\epsilon}^s(\pm\infty),V_d)&=m^+(Q(V_{\epsilon}^u(\pm\infty),V_{\epsilon}^s(\pm\infty),V_d))+\dim(V_{\epsilon}^u(\pm\infty)\cap V_d) \\ & \qquad-\dim(V_{\epsilon}^u(\pm\infty)\cap V_{\epsilon}^s(\pm\infty)\cap V_d) \\&=m^+(Q(V_{\epsilon}^u(\pm\infty),V_{\epsilon}^s(\pm\infty),V_d))
\end{align*}
Similarly,
\begin{align*}
\iota(V_{\epsilon}^s(\pm\infty),V_{\epsilon}^u(\pm\infty),V_d)
=m^+(Q(V_{\epsilon}^s(\pm\infty),V_{\epsilon}^u(\pm\infty),V_d))
\end{align*}
Based on \cite{2026morseindextheoremheteroclinic}, when $V_d \pitchfork V_{\epsilon}^u(\pm\infty)$, $V_d \pitchfork V_{\epsilon}^s(\pm\infty)$, we can write
 \[
V_{\epsilon}^u(\pm\infty)=
\left\{\begin{pmatrix}N^{\pm}_{\epsilon}u\\u\end{pmatrix} : u\in\mathbb{R}^n \right\},
\quad
V_{\epsilon}^s(\pm\infty)= \left\{ \begin{pmatrix} M^{\pm}_{\epsilon}u\\ u \end{pmatrix} : u\in\mathbb{R}^n \right\}
\]
with symmetric matrices $N^{\pm}_{\epsilon}, M^{\pm}_{\epsilon}$. For $u\in \mathbb{R}^n$,
\[
\begin{pmatrix} N^{\pm}_{\epsilon}u\\ u \end{pmatrix} = \begin{pmatrix} M^{\pm}_{\epsilon}u\\u \end{pmatrix}
+\begin{pmatrix} (N^{\pm}_{\epsilon}-M^{\pm}_{\epsilon})u\\ 0 \end{pmatrix}.
\]
from the definition of the triple index,
\begin{align*}
&Q(V_{\epsilon}^{u}(\pm\infty), V_{\epsilon}^{s}(\pm\infty),V_d)
\left(
\begin{pmatrix}
N^{\pm}_{\epsilon}u\\u\end{pmatrix},
\begin{pmatrix}
N^{\pm}_{\epsilon}u\\u \end{pmatrix} \right)\\ =&
\left\langle
\begin{pmatrix}
0 & -I\\ I & 0\end{pmatrix} \begin{pmatrix} M^{\pm}_{\epsilon}u\\ u \end{pmatrix},
\begin{pmatrix} (N^{\pm}_{\epsilon}-M^{\pm}_{\epsilon})u\\0\end{pmatrix}
\right\rangle\\ =& \bigl\langle (M^{\pm}_{\epsilon}-N^{\pm}_{\epsilon})u,u\bigr\rangle.
\end{align*}
Similarly,
\begin{align*}
    &Q(V_{\epsilon}^{s}(\pm\infty), V_{\epsilon}^{u}(\pm\infty),V_d)
\left(
\begin{pmatrix}
M^{\pm}_{\epsilon}u\\u\end{pmatrix},
\begin{pmatrix}
M^{\pm}_{\epsilon}u\\u \end{pmatrix} \right)\\=&
\bigl\langle (N^{\pm}_{\epsilon}-M^{\pm}_{\epsilon})u,u\bigr\rangle.
\end{align*}
Thus, the sign of the triple index is determined by $M^{\pm}_{\epsilon}-N^{\pm}_{\epsilon}$. According to Lemma $3.9$ in \cite{2026morseindextheoremheteroclinic}, for sufficiently large values of $\epsilon>0$, the matrix $M^{\pm}_\epsilon$ is negative definite, $N^{\pm}_\epsilon$ is positive definite, hence $M^{\pm}_{\epsilon}-N^{\pm}_{\epsilon}$ is negative definite. Therefore,
\[
m^+(Q(V_{\epsilon}^u(\pm\infty),V_{\epsilon}^s(\pm\infty),V_d))=0 ,\;
m^+(Q(V_{\epsilon}^s(\pm\infty),V_{\epsilon}^u(\pm\infty),V_d))=n.
\]
for large $\epsilon>0$. On the other hand, 
\[\begin{pmatrix}N^{\pm}_{\epsilon}u\\u\end{pmatrix}=\begin{pmatrix}M^{\pm}_{\epsilon}u\\u\end{pmatrix} \quad\text{is equivalent to} \quad (M^{\pm}_{\epsilon}-N^{\pm}_{\epsilon})u = 0 ,\]
since for any $\epsilon\geq0$, $V^u_\epsilon(\pm\infty)\pitchfork V^s_\epsilon(\pm\infty)$, we have
$u=0$, then $M^{\pm}_{\epsilon}-N^{\pm}_{\epsilon}$ is non-degenerate, hence for any $\epsilon \geq 0$, $M^{\pm}_{\epsilon}-N^{\pm}_{\epsilon}$ is negative definite. Therefore, we have
\begin{equation*}
m^+(Q(V_{\epsilon}^u(\pm\infty),V_{\epsilon}^s(\pm\infty),V_d))=0,\;m^+(Q(V_{\epsilon}^s(\pm\infty),V_{\epsilon}^u(\pm\infty),V_d))=n
\end{equation*}
for all $\epsilon \geq0$, which implies
\[ \iota(V_{\epsilon}^u(\pm\infty),V_{\epsilon}^s(\pm\infty),V_d)=0,\;\iota(V_{\epsilon}^s(\pm\infty),V_{\epsilon}^u(\pm\infty),V_d)=n \]for all $\epsilon \geq0$. Combining this with (\ref{trip1}), we get
\begin{equation*}
    \begin{aligned}    &s(V^u_{\epsilon}(\pm\infty),V_d,V_d,V^s_{\epsilon}(\pm\infty))=\iota(V_d,V^s_{\epsilon}(\pm\infty),V_d)-\iota(V^u_{\epsilon}(\pm\infty),V^s_{\epsilon}(\pm\infty),V_d)=n,\\
&s(V^s_{\epsilon}(\pm\infty),V_d,V_d,V^u_{\epsilon}(\pm\infty))=\iota(V_d,V^u_{\epsilon}(\pm\infty),V_d)-\iota(V^s_{\epsilon}(\pm\infty),V^u_{\epsilon}(\pm\infty),V_d)=0.
    \end{aligned}
\end{equation*}
This completes the proof.
\end{proof}
\begin{lem} \label{a2}
For any $\epsilon\geq0$, $\tau_{1}<\tau_{2}$, we have
\begin{equation*}
\begin{aligned}
&\mu(V_{d},\gamma_{\epsilon}(\tau,\tau_{1})V_{d};[\tau_{1},\tau_{2}])-\mu(V_{d},V_{\epsilon}^{u}(\tau);[\tau_{1},\tau_{2}])\\=&s( V_{\epsilon}^{u}(\tau_{1}),V_{d},V_{d},\gamma_{\epsilon}(\tau_{1},\tau_{2})V_{d}),\\
&\mu(V_{d},\gamma_{\epsilon}(\tau,\tau_{1})V_{d};[\tau_{1},\tau_{2}])+\mu(V_{\epsilon}^{s}(\tau), V_{d};[\tau_{1},\tau_{2}])\\=&s(V_{\epsilon}^{s}(\tau_{2}),\gamma_{\epsilon}(\tau_{2},\tau_{1})V_{d},\gamma_{\epsilon}(\tau_{2},\tau_{1})V_{d},V_{d})+\dim(V_{\epsilon}^{s}(\tau_{1})\cap V_{d})-\dim(V_{\epsilon}^{s}(\tau_{2})\cap V_{d}).
\end{aligned}
\end{equation*}
\end{lem}
\begin{proof}
    The proofs of both equalities use homotopy deformation. The proof of the first equality has been given in Lemma 3.3 of \cite{HOY21}, and we provide a similar proof for the second equality here. Let $\Lambda_{s}, s\in[0,1]$ be a continuous path of Lagrangian subspaces satisfying
    $\Lambda_{0}=V_{\epsilon}^{s}(\tau_{1})$ and $\Lambda_{1}=V_{d}$. By the homotopy invariant property of the Maslov index,
    \[
    \begin{aligned}
    &
    \mu(V_{d},\gamma_{\epsilon}(\tau,\tau_{1})V_{d};[\tau_{1},\tau_{2}])-\mu(V_{d},V_{\epsilon}^{s}(\tau) ;[\tau_{1},\tau_{2}])\\=&\mu(V_{d},\gamma_{\epsilon}(\tau_{2},\tau_{1})\Lambda_{s};s\in[0,1])-\mu(V_{d},\Lambda_{s};s\in[0,1])\\=&
    \mu(\gamma_{\epsilon}(\tau_{1},\tau_{2})V_{d},\Lambda_{s};s\in[0,1])-\mu(V_{d},\Lambda_{s};s\in[0,1])\\=&
    s(V_{\epsilon}^{s}(\tau_{1}),V_{d},V_{d},\gamma_{\epsilon}(\tau_{1},\tau_{2})V_{d})\\=&
    s(V_{\epsilon}^{s}(\tau_{2}),\gamma_{\epsilon}(\tau_{2},\tau_{1})V_{d},\gamma_{\epsilon}(\tau_{2},\tau_{1})V_{d},V_{d}).
    \end{aligned}
    \]
On the other hand, by the symmetry property of the Maslov index (See Appendix A.1), we have
\[
\mu(V_{\epsilon}^{s}(\tau),V_{d};[\tau_{1},\tau_{2}])
=-\mu(V_{d},V_{\epsilon}^{s}(\tau)
;[\tau_{1},\tau_{2}])
+\dim(V_{\epsilon}^{s}(\tau_{1})\cap V_{d})-\dim(V_{\epsilon}^{s}(\tau_{2})\cap V_{d}).
\]
hence we obtain our second equality.
\end{proof}
\begin{lem}\label{a3}
Under (L1) and (H1), there exists $\hat\epsilon>0$ such that for any $\epsilon\in(0,\hat\epsilon)$, 
\begin{align*}
\mu(V_\epsilon^s(-\tau),V_\epsilon^u(\tau);\tau\in\mathbb R^-)&=\mu(V_\epsilon^s(+\infty),V_\epsilon^u(\tau);\tau\in\mathbb R)\\
&=\mu(V_d,V_\epsilon^u(\tau);\tau\in\mathbb R) -s(V_\epsilon^u(-\infty),V_\epsilon^u(+\infty), V_\epsilon^s(+\infty),V_d)\\
&=\mu(V_d,V_\epsilon^u(\tau);\tau\in\mathbb R)-\iota(V_{\epsilon}^{u}(-\infty),V^{s}_{\epsilon}(+\infty),V_{d}).
\end{align*}
where the Maslov indices are defined on unbounded intervals (see Appendix A.2). 
\end{lem}
\begin{proof}
    By Lemma \ref{trasv}, $V_\epsilon^s(0) \pitchfork V_\epsilon^u(0)$, then for any $\tau\geq0$, $V_\epsilon^s(\tau) \cap V_\epsilon^u(\tau)=\gamma_\epsilon(\tau,0)(V_\epsilon^s(0) \cap V_\epsilon^u(0))=\{0\}$, and by Lemma \ref{Lem-HPWQ}, we have $V_\epsilon^s(+\infty) \cap V_\epsilon^u(+\infty)=\{0\}$. Then 
\begin{equation} \label{cap=0}
V_\epsilon^s(\tau) \cap V_\epsilon^u(\tau)=\{0\}, \text{ for any } \tau \in [0,+\infty] 
\end{equation}
As in Appendix A.2, let $\tau(s)=\tan(\frac{\pi s}{2}), s\in[-1,1]$ and 
\[\mathcal{H}(r,\sigma)=\bigl(V_\epsilon^s (\tau(r+(r-1)\sigma)),V_\epsilon^u(\tau(r+(r+1)\sigma))\bigr)\]
where $(r,\sigma)\in[0,1]\times[-1,0]$, then 
\[ \mathcal{H}(r,-1)=\bigl(V_\epsilon^s(+\infty), V_\epsilon^u(-\infty)\bigr), \mathcal{H}(r,0)=\bigl(V_\epsilon^s(\tau(r)), V_\epsilon^u(\tau(r))\bigr)\]
\[\mathcal{H}(0,\sigma)=\bigl(V_\epsilon^s(\tau(-\sigma)),V_\epsilon^u(\tau(\sigma))\bigr),\mathcal{H}(1,\sigma)=\bigl(V_\epsilon^s(+\infty),V_\epsilon^u(\tau(2\sigma+1))\bigr)\]
Since $\dim (V_\epsilon^s(+\infty)\cap V_\epsilon^u(-\infty))$ is constant, and by \eqref{cap=0}, we have 
$\dim (V_\epsilon^s(\tau(r))\cap V_\epsilon^u(\tau(r)))=0$, for any $r\in [0,1]$, then by homotopy invariance (Appendix A.1 Property II), we have 
\[\mu(V_\epsilon^s(\tau(-\sigma)),V_\epsilon^u(\tau(\sigma)),\sigma\in [-1,0])=\mu (V_\epsilon^s(+\infty),V_\epsilon^u(\tau(2\sigma+1)),\sigma\in [-1,0])\]
 By the definition of the Maslov index on unbounded intervals, we have 
\[\mu(V_\epsilon^s(-\tau),V_\epsilon^u(\tau);\tau\in\mathbb R^-)=\mu(V_\epsilon^s(+\infty),V_\epsilon^u(\tau);\tau\in\mathbb R).\]
This completes the proof of the first equality. Morever, by the definition of the  H\"ormander index, \[s(V_\epsilon^u(-\infty),V_\epsilon^u(+\infty), V_\epsilon^s(+\infty),V_d)=\mu(V_d,V_\epsilon^u(\tau);\tau\in\mathbb R) -\mu(V_\epsilon^s(+\infty),V_\epsilon^u(\tau);\tau\in\mathbb R).\]
and 
\[
\begin{aligned}
s(V_{\epsilon}^{u}(-\infty),V^{u}_{\epsilon}(+\infty),V^{s}_{\epsilon}(+\infty),V_{d})=&\iota(V_{\epsilon}^{u}(-\infty),V^{s}_{\epsilon}(+\infty),V_{d})-\iota(V^{u}_{\epsilon}(+\infty),V^{s}_{\epsilon}(+\infty),V_{d})\\=&\iota(V_{\epsilon}^{u}(-\infty),V^{s}_{\epsilon}(+\infty),V_{d}),
\end{aligned}
\]
where $\iota(V^{u}_{\epsilon}(+\infty),V^{s}_{\epsilon}(+\infty),V_{d})=0$ follows from Lemma \ref{a1}. This completes the proof.
\end{proof}

\subsection{The Morse index theorem for the perturbed Hamiltonian system}
In this section, by using the lemmas in Section \ref{Lemmas for perturbe}, we first
obtain the Morse index theorem for the perturbed linear Hamiltonian system (\ref{pert-sys}).
\begin{thm}\label{inde-rela1}
Under $(L1)$ and $(H1)$, for any $\epsilon\geq0$, we have 
\[
\mathcal{M}_{\infty}(\mathcal{A}_{\epsilon})=\mu_{\infty}(B_{\epsilon}).
\]
Moreover, there exists $\hat{\epsilon}>0$ such that for any
$\epsilon\in(0,\hat{\epsilon})$, we have
\[
\begin{aligned}
m(\mathcal{A}_{\epsilon})&=\mathcal{M}_{\infty}(\mathcal{A}_{\epsilon})\\
&=\mu(V^s_{\epsilon}(+\infty),V_{\epsilon}^{u}(\tau):\tau\in\mathbb{R})+\iota(V_{\epsilon}^{u}(-\infty),V_{\epsilon}^{s}(+\infty),V_{d}).
\end{aligned}
\]
\end{thm}
\begin{rem}\label{rem-epsi}
  In Theorem \ref{inde-rela1}, under $(L1)$ and $(H1)$, the first equality 
\[
\mathcal{M}_{\infty}(\mathcal{A}_{\epsilon})=\mu_{\infty}(B_{\epsilon}),
\]
holds for all $\epsilon\geq0$, $\epsilon$  does not require sufficiently small restrictions. In particular, for $\epsilon=0$,
we have
\[
\mathcal{M}_{\infty}(\mathcal{A})=\mu_{\infty}(B).
\]
\end{rem}
\begin{proof}
From Lemma \ref{a2}, for any $\tau_1<0<\tau_2$, we have
\begin{equation}\label{formu2}
\begin{aligned}
    &\mu(V_d,\gamma_{\epsilon}(\tau,\tau_1)V_d,\tau \in [\tau_1,\tau_2] )-s(V^u_{\epsilon}(\tau_1),V_d,V_d,\gamma_{\epsilon}(\tau_1,\tau_2)V_d)\\=& \mu(V_d, V_{\epsilon}^u(\tau),\tau \in[\tau_1,\tau_2])
\end{aligned}
\end{equation} 
First, $|s(V^u_{\epsilon}(\tau_1),V_d,V_d,\gamma_{\epsilon}(\tau_1,\tau_2)V_d)|\leq2n$, then $\mathcal{M}_{\infty}(\mathcal{A}_{\epsilon})=+\infty$ if and only if $\mu_{\infty}(B_{\epsilon})=+\infty.$ Second,
we consider the case $\mu_{\infty}(B_{\epsilon})<+\infty,$ from Lemma \ref{Lem-HPWQ} and Lemma \ref{trasv}, for any $\epsilon\geq0$, we have $\lim_{\tau_1\to-\infty}V^{u}_{\epsilon}(\tau_1)=V^{u}_{\epsilon}(-\infty)\pitchfork V_{d}$.
Furthermore, 
\[
\mu_{\infty}(B_\epsilon)=\sum_{\tau\in \mathbb{R}}\dim V_{d}\cap V_{\epsilon}^{u}(\tau)<+\infty.
\]
This implies that there exists sufficiently large $\tilde{\tau}_2>0$ such that $V_d \pitchfork V_{\epsilon}^u(\tau_2), \forall \tau_2 \geq \tilde{\tau}_2$. Hence for fixed $\tau_2 \geq \tilde{\tau}_2$, by Theorem \ref{lim0} $(b)$, we have $\lim\limits_{\tau_1 \to-\infty}
\gamma_{\epsilon}(\tau_1,\tau_2)V_d = V_{\epsilon}^s(-\infty)$. Since $V_{\epsilon}^s(-\infty) \pitchfork V_{d}$ by Lemma \ref{Lem-HPWQ}, we obtain \[
\lim_{\tau_1\to -\infty}s(V_{\epsilon}^u(\tau_1),V_d,V_d,\gamma_{\epsilon}(\tau_1,\tau_2)V_d)=s(V_{\epsilon}^u(-\infty),V_d,V_d,V_{\epsilon}^s(-\infty))=n,\] the last equality is from Lemma \ref{a1}. Taking the limit of equality (\ref{formu2}) and by Remark \ref{independent}, we get
\begin{align*}
    \mathcal{M}_{\infty}(\mathcal{A}_{\epsilon})&=\lim_{\tau_2 \to +\infty} \lim_{\tau_1 \to -\infty} m ( A_{\epsilon}[\tau_1, \tau_2])\\&=\lim_{\tau_2 \to +\infty} \lim_{\tau_1 \to -\infty}\mu(V_{d},\gamma_{\epsilon}(\tau,\tau_1)V_{d};\tau\in[\tau_1,\tau_2])-n\\&=\mu_{\infty}(B_{\epsilon}),\;\text{for all}\;
\epsilon\geq0.
\end{align*}
This completes the proof of the first equality.

For the second and third equalities, based on Lemma
\ref{a3}, we know that there exists $\hat \epsilon>0$, for any $\epsilon \in (0,\hat \epsilon)$
\begin{align}\label{form4}
    \mu(V_\epsilon^s(-\tau),V_\epsilon^u(\tau);\tau\in\mathbb R^-)\nonumber&=
\mu(V_{\epsilon}^s(+\infty),V_{\epsilon}^u(\tau);\mathbb{R})
\\&=\mu(V_{d},V_{\epsilon}^{u}(\tau);\mathbb{R})-\iota(V_{\epsilon}^{u}(-\infty),V^{s}_{\epsilon}(+\infty),V_{d}).
\end{align}
On the other hand, Theorem \ref{H-P-W-X-25} tells us that
\begin{equation}\label{form5}
m(\mathcal{A}_{\epsilon})= \mu(V_\epsilon^s(-\tau),V_\epsilon^u(\tau);\tau\in\mathbb R^-)+\iota(V_{\epsilon}^{u}(-\infty),V^{s}_{\epsilon}(+\infty),V_{d}),
\end{equation}
then we have
\bea\label{form6}
\begin{aligned}
m(\mathcal{A}_{\epsilon})&=\mu(V_{d},V_{\epsilon}^{u}(\tau);\mathbb{R})\\
&=\mu(V^s_{\epsilon}(+\infty),V_{\epsilon}^{u}(\tau):\tau\in\mathbb{R})+\iota(V_{\epsilon}^{u}(-\infty),V_{\epsilon}^{s}(+\infty),V_{d}).
\end{aligned}
\eea
Moreover, by Lemma \ref{trasv}, we can choose $\hat{\epsilon}>0$ sufficiently small such that for any $\epsilon\in(0,\hat{\epsilon})$, $V_{\epsilon}^u(0)\pitchfork V^{s}_{\epsilon}(0)$, then by the definition of the asymptotic Maslov index \ref{asym-Maslov} and Remark \ref{asym-Maslov-rem},
we know $\mu_{\infty}(B_{\epsilon})=\mu(V_{d},V_{\epsilon}^{u}(\tau);\mathbb{R})$.
Combine with the equalities (\ref{form6}),  and the already-proved equality $\mathcal{M}_{\infty}(\mathcal{A}_{\epsilon })=\mu_{\infty}(B_{\epsilon})$, we obtain 
there exists $\hat{\epsilon}>0$ such that for all $\epsilon\in(0,\hat{\epsilon})$, 
\[
\begin{aligned}
m(\mathcal{A}_{\epsilon })=\mathcal{M}_{\infty}(\mathcal{A}_{\epsilon })=\mu(V^s_{\epsilon}(+\infty),V_{\epsilon}^{u}(\tau):\tau\in\mathbb{R})+\iota(V_{\epsilon}^{u}(-\infty),V_{\epsilon}^{s}(+\infty),V_{d}),
\end{aligned}
\]
and the proof is finished.
\end{proof}
For the Morse index theorem on the half-line, we have
\begin{thm}\label{inde-rela2}
Under $(L1)$ and $(H1)$, there exists $\hat{\epsilon}>0$ such that for any $\epsilon\in(0,\hat{\epsilon})$, we have
\begin{equation*}
\begin{aligned}
&m(\mathcal{A}_{\epsilon,V_{d}}^{+})=\mathcal{M}_{+\infty}(\mathcal{A}_{\epsilon})=-\mu_{+\infty}(B_{\epsilon}),\\&
m(\mathcal{A}_{\epsilon,V_{d}}^{-})=\mathcal{M}_{-\infty}(\mathcal{A}_{\epsilon})=\mu_{-\infty}(B_{\epsilon}).
\end{aligned}
\end{equation*}
\end{thm}
\begin{proof}
    From Lemma \ref{a2}, for any $\hat{\tau}<0$, we have
    \begin{equation*}
    \begin{aligned}
    &\mu(V_{d},\gamma_{\epsilon}(\tau,\hat{\tau})V_{d};[\hat{\tau},0])-\mu(V_{d}, V_{\epsilon}^{u}(\tau);[\hat{\tau},0])\\=&s( V_{\epsilon}^{u}(\hat{\tau}),V_{d},V_{d},\gamma_{\epsilon}(\hat{\tau},0)V_{d}),\\
    &\mu(V_{d},\gamma_{\epsilon}(\tau,0)V_{d};[0,-\hat{\tau}])+\mu(V_{\epsilon}^{s}(\tau), V_{d};[0,-\hat{\tau}])\\=&s(V_{\epsilon}^{s}(-\hat{\tau}),\gamma_{\epsilon}(-\hat{\tau},0)V_{d},\gamma_{\epsilon}(-\hat{\tau},0)V_{d},V_{d})+\dim(V_{\epsilon}^{s}(0)\cap V_{d})-\dim(V_{\epsilon}^{s}(-\hat{\tau})\cap V_{d}),
    \end{aligned}
    \end{equation*}
By Lemma \ref{trasv}, with $V_{d}$, there exists $\hat{\epsilon}>0$ such that for any $\epsilon\in(0,\hat{\epsilon})$, we have $V_{\epsilon}^{u}(0)\pitchfork V_{d},V_{\epsilon}^{s}(0)\pitchfork V_{d}$ and
\[
\begin{aligned}
&\lim_{\hat{\tau}\to-\infty}\gamma_{\epsilon}(-\hat{\tau},0)V_{d}
=V_{\epsilon}^{u}(+\infty),\;\lim_{\hat{\tau}\to-\infty}V_{\epsilon}^{s}(-\hat{\tau})=V_{\epsilon}^{s}(+\infty),\\
&\lim_{\hat{\tau}\to-\infty}\gamma_{\epsilon}(\hat{\tau},0)V_{d}
=V_{\epsilon}^{s}(-\infty),\;\lim_{\hat{\tau}\to-\infty}V_{\epsilon}^{u}(\hat{\tau})=V_{\epsilon}^{u}(-\infty).
\end{aligned}
\]
Moreover, Lemma \ref{Lem-HPWQ} implies $V_{\epsilon}^{s}(\pm\infty)\pitchfork V_{d}, V_{\epsilon}^{u}(\pm\infty)\pitchfork V_{d}$. Therefore, we take the limit on both sides of the above equalities, we have
\[
\begin{aligned}
&\lim_{\hat{\tau}\to-\infty}\mu(V_{d},\gamma_{\epsilon}(\tau,\hat{\tau})V_{d};[\hat{\tau},0])-\mu_{-\infty}(B_{\epsilon})\\=&s( V_{\epsilon}^{u}(-\infty),V_{d},V_{d}, V^{s}_{\epsilon}(-\infty))\\=&n,\\
&\lim_{\hat{\tau}\to-\infty}\mu(V_{d},\gamma_{\epsilon}(\tau,0)V_{d};[0,-\hat{\tau}])+\mu_{+\infty}(B_{\epsilon})\\=&s(V_{\epsilon}^{s}(+\infty),V_{\epsilon}^{u}(+\infty),V_{\epsilon}^{u}(+\infty),V_{d})\\=&\iota(V_{\epsilon}^{s}(+\infty),V_{\epsilon}^{u}(+\infty),V_{d})-\iota(V_{\epsilon}^{u}(+\infty),V_{\epsilon}^{u}(+\infty),V_{d})\\=&n.
\end{aligned}
\]
The last equality is from Lemma \ref{a1}. Therefore, we have
\[
\mathcal{M}_{+\infty}(\mathcal{A}_\epsilon)=-\mu_{+\infty}(B_{\epsilon}),\; \mathcal{M}_{-\infty}(\mathcal{A}_\epsilon)=\mu_{-\infty}(B_{\epsilon}),
\]
Also, from Remark 
\ref{asym-Maslov-rem}, we know $\mu_{+\infty}(B_{\epsilon})=\mu(V_{\epsilon}^{s}(\tau), V_{d};\mathbb{R}^{+})$
and $\mu_{-\infty}(B_{\epsilon})=\mu(V_{d},V_{\epsilon}^{u}(\tau);\mathbb{R}^{-})$. This combines with the following formulas in Theorem \ref{H-P-W-X-25},
\[
m(\mathcal{A}_{\epsilon,V_{d}}^{+})=-\mu(V_{\epsilon}^{s}(\tau), V_{d};\mathbb{R}^{+}),\;
m(\mathcal{A}_{\epsilon,V_{d}}^{-})=\mu(V_{d},V_{\epsilon}^{u}(\tau);\mathbb{R}^{-}).
\]
we get our theorem.
\end{proof}
\subsection{Proof of the Morse index theorem}
First, we need the following useful lemma.
\begin{lem}\label{lem:5.2}
Assume (L1) holds, if $m(\mathcal{A})<+\infty$, then the essential spectrum
$\sigma_{ess}(\mathcal{A})\subset [0,+\infty)$ and
for any $\epsilon>0$, the operator
$\mathcal{A}_{\epsilon}$ must be Fredholm. This property also holds for $\mathcal{A}_{L_{0}}^{\pm}$.
\end{lem}
\begin{proof}
If $\sigma_{ess}(\mathcal{A})=\emptyset$, then the result
is trivial. Assume that
$\emptyset\neq\sigma_{ess}(\mathcal{A})\not\subset
[0,+\infty)$, then there exists $\lambda<0$ such that
$\lambda\in\sigma_{ess}(\mathcal{A})$, hence
$\mathcal{A}-\lambda I$ is not Fredholm, there must exist an orthonormal sequence $\{e_n\}$
such that 
$\|(\mathcal{A}-\lambda I)e_n\|\to 0$, which implies that, for any integer $N>0$,
one can choose $N$ vectors from this sequence
such that the quadratic form associated with
$\mathcal A$ is negative definite on their span. This contradicts $m(\mathcal A)<+\infty$, therefore,
$\sigma_{ess}(\mathcal{A})\subset [0,+\infty)$.
This further implies for any $\epsilon>0$,
$\sigma_{ess}(\mathcal{A}_\epsilon)\subset
[\epsilon,+\infty)$, then
$0\notin\sigma_{ess}(\mathcal{A}_\epsilon)$,
which means $\mathcal{A}_\epsilon$ is Fredholm.
\end{proof}
\begin{lem}\label{monoto}
Under condition $(L1)$,
\[
m(\mathcal{A})\geq\mathcal{M}_{\infty}(\mathcal{A}),\;
m(\mathcal{A}^{\pm}_{V_{d}})\geq\mathcal{M}_{\pm\infty}(\mathcal{A}).
\]
\end{lem}
\begin{proof}
We only prove $m(\mathcal A)\geq \mathcal M_\infty(\mathcal A)$, the other cases are similar. If $m(\mathcal A)=+\infty$, the inequality naturally holds. Now, suppose that $m(\mathcal A)<+\infty$ and
$\mathcal M_\infty(\mathcal A)>m(\mathcal A)$.
From the definition of $\mathcal M_\infty(\mathcal A)$,
there exists $\tau_1<0$ such that
\[
m(\mathcal A[\tau_1,-\tau_1])>m(\mathcal A).
\]
We can choose $\delta>0$ sufficiently small such that
for any $\eta\in(0,2\delta)$,
\[
m(\mathcal A_\eta[\tau_1,-\tau_1])
=m(\mathcal A[\tau_1,-\tau_1])>m(\mathcal A).
\]
On the other hand, by Lemma \ref{lem:5.2} and Theorem \ref{fredholm}, the Hamiltonian system associated with $\mathcal A_\delta$
satisfies condition (H1).
Applying Theorem \ref{inde-rela1} to $\mathcal A_\delta$,
we can choose $\epsilon\in(0,\delta)$
sufficiently small such that
\[
m(\mathcal A_{\delta+\epsilon})
=\mathcal M_\infty(\mathcal A_{\delta+\epsilon}).
\]
Consequently,
\[
m(\mathcal A)\geq m(\mathcal A_{\delta+\epsilon})=\mathcal M_\infty(\mathcal A_{\delta+\epsilon})\geq m(\mathcal A_{\delta+\epsilon}[\tau_1,-\tau_1])>m(\mathcal A),
\]
which is a contradiction.
This implies $m(\mathcal A)\geq\mathcal M_\infty(\mathcal A)$.
\end{proof}

\begin{proof}[\textbf{Proof of Main Theorem \ref{index thm 1}:}]
Under $(L1)$ and $(H1)$, from Theorem \ref{fredholm} and Theorem \ref{H-P-W-X-25}, we know $\mathcal{A}$ is Fredholm and $m(\mathcal{A})<+\infty$. Then we can take $\hat{\epsilon}>0$ small enough such that for any $\epsilon\in(0,\hat{\epsilon})$,
$$
m(\mathcal{A})=m(\mathcal{A}_{\epsilon}).
$$
and also Theorem \ref{inde-rela1} holds, that is 
$$
m(\mathcal{A}_{\epsilon})=\mathcal{M}_{\infty}(\mathcal{A}_{\epsilon}),
$$
hence
 \begin{align*}
 m(\mathcal{A}) 
 =\mathcal{M}_{\infty}(\mathcal{A}_{\epsilon}) 
 \leq\mathcal{M}_{\infty}(\mathcal{A}),
 \end{align*}  

where the inequality follows from the fact that $\mathcal{A}_\epsilon\geq \mathcal{A}$. On the other hand, Lemma \ref{monoto} implies 
$$
m(\mathcal{A})\geq\mathcal{M}_{\infty}(\mathcal{A}),
$$
hence we have $m(\mathcal{A})=\mathcal{M}_{\infty}(\mathcal{A})$, combining this with Remark \ref{rem-epsi}, we have
\begin{equation}\label{1.5}
m(\mathcal{A})=\mathcal{M}_{\infty}(\mathcal{A})=\mu_{\infty}(B).
\end{equation}
Moreover, we only assume that $(L_1)$ holds and $m(\mathcal{A})<+\infty$, we shall have 
$$
m(\mathcal{A})=\mathcal{M}_{\infty}(\mathcal{A}).
$$
We can take
$\hat{\epsilon}>0$ small enough such that for any
$\epsilon\in(0,\hat{\epsilon})$, we have
\[
    m(\mathcal{A})=m(\mathcal{A}_{\epsilon}).
\]
From Lemma \ref{lem:5.2}, we know
$\mathcal{A}+\epsilon I$ is Fredholm, then Theorem \ref{fredholm}
implies this is equivalent to $JB_{\epsilon}(\pm\infty)$
is hyperbolic, hence $(H1)$ holds for
$\mathcal{A}_{\epsilon}$, applying \eqref{1.5}, we know that
\[
    m(\mathcal{A}_{\epsilon})
    =\mathcal{M}_{\infty}(\mathcal{A}_{\epsilon})
    \leq\mathcal{M}_{\infty}(\mathcal{A}),
\]
the last inequality from the fact
$\mathcal{A}_{\epsilon}\geq\mathcal{A}$.
Then we have
$m(\mathcal{A})\leq\mathcal{M}_{\infty}(\mathcal{A})$,
combining this with Lemma \ref{monoto}, we obtain
\[
    m(\mathcal{A})=\mathcal{M}_{\infty}(\mathcal{A}).
\]
\end{proof}

\begin{proof}[\textbf{Proof of Main Theorem \ref{index thm 2}:}]
Under $(L1)$ and $(H1)$, from Theorem \ref{fredholm} and Theorem \ref{H-P-W-X-25}, we know $\mathcal{A}_{V_{d}}^{\pm}$ is Fredholm and $m(\mathcal{A}_{V_{d}}^{\pm})<+\infty$. Then we can take $\hat{\epsilon}>0$ small enough such that for any $\epsilon\in(0,\hat{\epsilon})$
\[
m(\mathcal{A}_{V_{d}}^{\pm})=m(\mathcal{A}_{\epsilon,V_{d}}^{\pm}),
\]
and also Theorem \ref{inde-rela2} holds, that is 
\begin{equation}\label{1.66}
m(\mathcal{A}_{\epsilon,V_{d}}^{\pm})=\mathcal{M}_{\pm\infty}(\mathcal{A}_{\epsilon})\leq\mathcal{M}_{\pm\infty}(\mathcal{A}),
\end{equation}
where the inequality follows from the fact that $\mathcal{A}_\epsilon \geq \mathcal{A}$. On the other hand, Lemma \ref{monoto} implies 
\[
m(\mathcal{A}_{V_{d}}^{\pm})\geq\mathcal{M}_{\pm\infty}(\mathcal{A}),
\]
hence we have 
\[m(\mathcal{A}_{V_{d}}^{\pm})=\mathcal{M}_{\pm\infty}(\mathcal{A}).\] 
Furthermore, Corollary \ref{H-P-W-X-25-cor2} tells us
that under condition $(L1)$ and $(H1)$, we have
\[
m(\mathcal{A}^{+}_{L_{0}})-m(\mathcal{A}^{+}_{V_{d}})=\iota(V_d,L_0;V^s(0)),
\]
\[
m(\mathcal{A}^{-}_{L_{0}})-m(\mathcal{A}^{-}_{V_{d}})=\iota(V^{u}(0),L_0;V_{d}).
\]
Therefore, we have proved the first two equalities in Theorem
 \ref{index thm 2}.
\\
Moreover, we only assume that $(L_1)$ holds and $m(\mathcal{A}_{V_{d}}^{\pm})<+\infty$, we shall have 
\[
    m(\mathcal{A}_{V_{d}}^{\pm})=\mathcal{M}_{\pm\infty}(\mathcal{A})
\]
We can take
$\hat{\epsilon}>0$ small enough such that for any
$\epsilon\in(0,\hat{\epsilon})$, we have
\[
    m(\mathcal{A}_{V_{d}}^{\pm})=m(\mathcal{A}_{\epsilon,V_{d}}^{\pm}).
\]
From Lemma \ref{lem:5.2}, we know
$\mathcal{A}_{\epsilon,V_{d}}^{+}(\mathcal{A}_{\epsilon,V_{d}}^{-})$ is Fredholm, then Theorem \ref{fredholm}
implies this is equivalent to $JB_{\epsilon}(+\infty)(JB_{\epsilon}(-\infty))$
is hyperbolic, hence $(H1)$ holds for
$\mathcal{A}_{\epsilon,V_{d}}^{\pm}$, applying \eqref{1.66}, we know that
\[
   m(\mathcal{A}_{\epsilon,V_{d}}^{\pm})=\mathcal{M}_{\pm\infty}(\mathcal{A}_{\epsilon})\leq\mathcal{M}_{\pm\infty}(\mathcal{A}),
\]
the last inequality from the fact
$\mathcal{A}_{\epsilon,V_{d}}^{\pm}\geq\mathcal{A}_{V_{d}}^{\pm}$.
Then we have
$m(\mathcal{A}_{V_{d}}^{\pm})\leq\mathcal{M}_{\pm\infty}(\mathcal{A})$,
this combine with Lemma \ref{monoto}, we obtain
\[
    m(\mathcal{A}_{V_{d}}^{\pm})=\mathcal{M}_{\pm\infty}(\mathcal{A}).
\]
Therefore, we obtain our main theorem.

\end{proof}

\appendix
\addtocontents{toc}{\protect\setcounter{tocdepth}{1}}
\vspace{2mm}

\section{A quick recap of the Maslov index}\label{sec:app-Maslov}

In this section, we briefly recall the definition and the basic properties of the Maslov index. Our basic references are \cite{CLM} and \cite{RS1} and references therein.

In the {\sc standard symplectic space} $(\mathbb{R}^{2k},\omega)$ a {\sc Lagrangian subspace}
is a linear subspace $L$ such that $L=L^\omega$ where $L^\omega$ denotes the symplectic orthogonal. We denote by $\Lambda(k)$ the set of all Lagrangian subspaces and we recall that $\Lambda(k)$ is a  compact and connected $k(k+1)/2$-dimensional smooth submanifold   of the Grassmannian of the $k$-dimensional subspaces of $\mathbb{R}^{2k}$.


\subsection{An axiomatic definition}

Given  two continuous paths of Lagrangian subspaces $t\mapsto L_1(t)$ and $t \mapsto L_2(t)$ with  $t\in[a,b]$, it is possible to define an integer-valued homotopy invariant known as {\bf  Maslov index for Lagrangian paths} and denoted by $\mu(L_1,L_2; [a, b])$. This  invariant is uniquely determined by a set of axioms listed as Property I to VII below. (For further details, we refer the interested reader to \cite{CLM} and references therein).

\textbf{Property I. (Reparametrization invariance) }
Let $\vr:[c,d]\rightarrow [a,b]$ be a continuous and piecewise smooth function satisfying $\vr(c)=a$, $\vr(d)=b$, then
 \begin{equation*}
\mu(L_1(t), L_2(t); [a,b])=\mu(L_1(\vr(\tau)), L_2(\vr(\tau));[c,d]).
\end{equation*}

\textbf{Property II. (Homotopy invariant with end points)} If two continuous
families of Lagrangian paths $(s,t) \mapsto L_1(s,t)$ and $(s,t)\mapsto L_2(s,t)$,
with $(s,t)\in [0,1] \times [a,b]$ satisfy the following property
$
\dim\big(L_1(s,a)\cap L_2(s,a)\big)=C_1,\; \dim(L_1(s,b)\cap L_2(s,b)) = C_2
$
for $\forall s \in[0,1]$ where $C_1, C_2$ are two constants integers,  then
\begin{equation*}
\mu(L_1(0,t), L_2(0,t))=\mu(L_1(1,t),L_2(1,t)).
\end{equation*}

\textbf{Property III. (Path additivity)}  If $a<c<b$, then
\begin{equation*}
\mu(L_1(t),L_2(t))=\mu(L_1(t),L_2(t); [a,c])+\mu(L_1(t),L_2(t); [c,b]).
\label{adp1.3}
\end{equation*}

\textbf{Property IV. (Symplectic invariance)} Let $\gamma \in C^0([a,b], \Sp(2n))$. Then
\begin{equation*}
\mu(L_1(t),L_2(t); [a,b])=\mu(\ga(t)L_1(t), \ga(t)L_2(t); [a,b]).
\end{equation*}

\textbf{Property V. (Symplectic additivity)} For $i=1,2$ let $(W_i, \omega_i)$ be  two symplectic spaces and we assume that  $L_i \in  C^0([a,b], \Lambda(W_1))$ and $L_i \in  C^0([a,b], \Lambda(W_2))$ for $i =1, 2$.  Then
\begin{equation*}
\mu(L_1(t)\oplus \widehat{L}_1(t),L_2(t)\oplus \widehat{L}_2(t); [a,b])= \mu(L_1(t),L_2(t))+
\mu(\widehat{L}_1(t),\widehat{L}_2(t); [a,b]).
\end{equation*}

\textbf{Property VI. (Symmetry)} For $i=1,2$ we let  $L_i \in  C^0([a,b],\Lambda(k))$. Then
\begin{equation*}  \mu(L_1(t), L_2(t); [a,b])= \dim L_1(a)\cap L_2(a)-\dim L_1(b)\cap L_2(b)  -\mu(L_2(t),L_1(t)).
\end{equation*}

\textbf{Property VII (Monotone property)}   For $j=1,2$ we let   $L_j(t)=\gamma_j(t)\,V$, where
\[
\begin{cases}
\dot \gamma_j(t)=JB_j(t)\gamma_j(t)\\
\ga_j(a)=I_{2k}.
\end{cases}
\]
If $B_1(t)\ge B_2(t)$ meaning that the quadratic form associated to $B_1(t)-B_2(t)$ is positive semidefinite, then for any $V_0,V_1\in \Lambda(k)$, we get
\begin{equation*}
 \mu(V_0, \gamma_1(t)V_1;[a,b])\ge  \mu(V_0, \gamma_2(t)V_1;[a,b]).
       \end{equation*}
Here is the additional property of Maslov index:

    \textbf{Property (Nullity)}  For a path of Lagrangian pairs $(L_1(t), L_2(t))$, $a \le t \le b$,  if $\dim (L_1(t) \cap L_2(t))$ is independent of $t$, and $L_1(t) \cap L_2(t)$ varies continuously, then \[\mu(L_1(t),L_2(t); [a,b])=0.\]

\subsection{The Maslov index on unbounded intervals}

Let $L_1(\tau),L_2(\tau):\mathbb R\to\Lambda(k)$ be continuous paths and assume that for $j=1,2$, the limits $L_j(\pm\infty)
:=\lim\limits_{\tau\to\pm\infty}L_j(\tau)\in\Lambda(k)$ exist. Set $\tau(s)=\tan(\frac{\pi s}{2}), -1<s<1$, and extend the paths $L_j(\tau(s))$ continuously to $[-1,1]$ by setting
\[
L_j(\tau(1))=L_j(+\infty),\quad L_j(\tau(-1))=L_j(-\infty)
\]
Define
\begin{equation*}
    \mu(L_1(\tau),L_2(\tau);\tau \in \mathbb R):= \mu(L_1(\tau (s)),L_2(\tau (s));s \in [-1,1]).
\end{equation*}
Recall the endpoint perturbation in the definition of the Maslov index in \cite[Section 4]{CLM}, there exists a sufficiently small $\hat{\delta}>0$ such that for any $\delta \in (0,\hat{\delta})$

 \[L_1(\tau(s)) \cap  e^{-\delta J}L_2(\tau(s) ) =\{0\}, s\in\{\pm1\}
 \]
 and define
 \begin{equation} \label{appendix def}
\mu(L_1(\tau(s)),L_2(\tau(s));s \in [-1,1])=\mu(L_1(\tau(s)), e^{-\delta J}L_2(\tau(s));s \in [-1,1]).
 \end{equation}
Since $\lim\limits_{s \to \pm1}L_j(\tau(s))=L_j(\tau(\pm1))$, then there exists $\hat s\in(0,1)$ sufficiently close to $1$, such that
\begin{equation} \label{appendix tran}
    L_1(\tau(s)) \cap  e^{-\delta J}L_2(\tau(s)) =\{0\}, \text{ if } |s|\geq \hat s,
\end{equation}
hence ${L}_1(\tau)\cap e^{-\delta J}{L}_2(\tau)=\{0\}\text{ if } |\tau|\geq \hat \tau=\tau(\hat s )$, for some $\hat{\tau}>0$ sufficiently
large. Combining the transversality condition \eqref{appendix tran} with the definition of the Maslov index \eqref{appendix def}, we have
\begin{align}\label{per-index-def}
    \mu(L_1(\tau),L_2(\tau);\tau \in \mathbb R)&=
\mu(L_1(\tau),e^{-\delta J} L_2(\tau);\tau \in \mathbb{R})\\&=\mu(L_1(\tau),e^{-\delta J} L_2(\tau);\tau \in [-\hat{\tau},\hat{\tau}]).
\end{align}
Similar conclusions hold for the cases $\mathbb{R}^+$ and $\mathbb{R}^-$.


\subsection{An efficient way to compute the Maslov index}

An efficient way to compute  the Maslov index is through the crossing forms introduced in \cite{RS1}.  For simplicity and since it is  enough for our purpose, we only briefly recall this procedure for the computation of the Maslov index for a path of Lagrangian subspaces with respect to a fixed Lagrangian subspace.

Let $\Lambda\in C^1([a,b], \Lambda(k))$ be a
$ C^1$-curve of Lagrangian subspaces with $\Lambda(a)=\Lambda$ and
let $V$ be a fixed Lagrangian subspace which is transversal to
$\Lambda$. For $v\in \Lambda$ and for small $t$, we define $w(t)\in V$ by requiring that $v+w(t)\in \Lambda(t)$. Then it is easy to check that
the  quadratic form  $Q$ defined by
\begin{equation}
Q(v)=\left.\dfrac{d}{dt}\right|_{t=t_0}\omega (v,w(t))
 \end{equation} is
independent of the choice of $V$ (cf.\cite{RS1} for further details). Now, given a Lagrangian subspace $W$, we say that $t$ is a {\bf crossing instant} of the path $t\mapsto \Lambda(t)$ with $W$ if $\dim\big(\Lambda(t)\cap W) \ge 1$.   At each crossing, we define  the {\bf crossing form} as follows
 \begin{equation}
 \Gamma(\Lambda(t),W,t)=Q|_{\Lambda(t)\cap W}
 \end{equation}
and we say that a crossing is  {\bf  regular} if the crossing
form is non-degenerate.
\begin{rem}
It is worth observing that in applications, the Lagrangian path $t\mapsto \Lambda(t)$ is usually defined pointwise  by $\Lambda(t)= \gamma(t)\, L$ where $t \mapsto \gamma(t)$ is a path of symplectic matrices corresponding to the fundamental solution of a Hamiltonian system. In this case the crossing form can be explicitly written in terms of the entries of the path $\gamma$. In fact, if the path is given by $\Lambda(t)=\gamma(t)\,L$ with $\gamma(t)\in \Sp(2k)$ and
$L\in \Lambda(k)$, then the crossing form is equal to
\[
\langle -\gamma(t)^TJ\dot{\gamma}(t)v,v\rangle \qquad \textrm{ for  } v\in
\gamma(t)^{-1}(\Lambda(t)\cap W)
\]
where $\langle\cdot, \cdot\rangle $ denotes the standard inner product of
$\mathbb{R}^{2k}$.
\end{rem}
Assuming that $t\mapsto \Lambda(t)$ is a regular path, meaning that each crossing
with $W$ is regular, the authors of \cite{LZ} proved that  the Maslov index can be computed as follows
\begin{equation}\label{eq:CLM-index}
 \mu(W,\Lambda(t);[a,b])=m^{+}(\Gamma(\Lambda(a),W,a))+\sum_{a<t<b}  \text{sgn}
(\Gamma(\Lambda(t),W,t))-m^-(\Gamma(\Lambda(b),W,b)),
\end{equation}
where the sum runs over all crossings $t\in(a,b)$ and where $m^{+},m$ denote the dimension of  positive and negative spectral subspaces whilst $\text{sgn}=m^{+}-m $ denote the signature.
\begin{rem}
We observe that by a sufficiently small perturbation a $ C^1$-path of
Lagrangian subspaces with fixed end points is regular.
\end{rem}
In several interesting cases, for instance in the case of Lagrangian systems satisfying the classical Legendre convexity condition, the curve of Lagrangian subspaces induced by the action of the phase flow of the corresponding Hamiltonian system on a fixed Lagrangian subspace is a  \textbf{plus curve} with respect to the Dirichlet Lagrangian subspace $V_d$. This means that the local contribution to the Maslov index is provided by the dimension of the intersection of the path with respect to $V_d$. So, in this specific case, we get that Equation~\eqref{eq:CLM-index} reduces to the following
\begin{equation*}
\mu(V_{d} ,\Lambda(t);[a,b])=\text{dim}(\Lambda(a)\cap V_{d} )+\sum_{a<t<b} \text{dim}(\Lambda(t)\cap V_{d} ).
\end{equation*}
For more details we refer the interested reader to
\cite{RS1}, \cite{huou2016collision}.

\subsection{Triple index and H\"ormander index}\label{A.3}

We now recall the triple index and the H\"ormander index, and their relation. Our main reference is \cite{zhou2018hormander}.

Let \(\alpha, \beta, \delta\) be isotropic subspaces of \((\mathbb{R}^{2n}, \omega)\). Define the quadratic form
\[
Q = Q(\alpha, \beta; \delta) : \alpha \cap (\beta + \delta) \to \mathbb{R}
\]
by
\[
Q(x_1, x_2) = \omega(y_1, z_2),
\]
where \(x_j \in \alpha \cap (\beta + \delta)\) is decomposed as \(x_j = y_j + z_j\) with \(y_j \in \beta\), \(z_j \in \delta\) (\(j = 1, 2\)). This is well defined; see \cite[Lemma 3.3]{zhou2018hormander}.

If \(\alpha, \beta, \delta\) are Lagrangian, then \cite[Lemma 3.3]{zhou2018hormander} shows
\[
\ker Q(\alpha, \beta; \delta) = \alpha \cap \beta + \alpha \cap \delta.
\]

\begin{defi}
   Let \(\alpha, \beta, \kappa \in \Lambda(n)\). The \textbf{triple index} of \((\alpha, \beta, \kappa)\) is
\[
\iota(\alpha, \beta, \kappa) = m^- (Q(\alpha, \delta; \beta)) + m^- (Q(\beta, \delta; \kappa)) - m^- (Q(\alpha, \delta; \kappa)),
\]
where \(\delta \in \Lambda(n)\) is any Lagrangian satisfying
\[
\delta \cap \alpha = \delta \cap \beta = \delta \cap \kappa = \{0\}.
\]
The right-hand side is independent of the choice of \(\delta\).
\end{defi}

A more direct expression is given in \cite[Lemma 3.13]{zhou2018hormander}:
\[
\iota(\alpha, \beta, \kappa) = m^+ (Q(\alpha, \beta; \kappa)) + \dim(\alpha \cap \kappa) - \dim(\alpha \cap \beta \cap \kappa),
\]
where \(m^+(\cdot)\) denotes the positive index of inertia. In particular, for any $\alpha,\beta \in \Lambda(n)$, we have \cite[Corollary 3.14]{zhou2018hormander}
\[
\iota(\alpha,\alpha,\beta)=\iota(\beta,\alpha,\alpha)=0,
\quad
\iota(\alpha,\beta,\alpha) =n-\dim(\alpha\cap\beta).
\]

We now turn to the H\"ormander index, which measures the change of Maslov index when the reference Lagrangian is varied.

Let \(V_0, V_1, L_0, L_1 \in \Lambda(n)\) and
\[
L \in \mathcal{C}^0([0, 1], \Lambda(n)), \quad L(0) = L_0, \quad L(1) = L_1,
\]
\[
V \in \mathcal{C}^0([0, 1], \Lambda(n)), \quad V(0) = V_0, \quad V(1) = V_1.
\]

\begin{defi}
 The \textbf{H\"ormander index} is
\begin{align*}
    s(L_0, L_1; V_0, V_1)& = \mu(V_1, L(t); t \in [0, 1]) - \mu(V_0, L(t); t \in [0, 1])\\
&= \mu(V(t), L_1; t \in [0, 1]) - \mu(V(t), L_0; t \in [0, 1]).
\end{align*}

\end{defi}
By homotopy invariance, this does not depend on the particular paths \(L, V\) connecting the endpoints; see \cite{RS1}.

For four given Lagrangian subspaces $\lambda_1, \lambda_2, \kappa_1, \kappa_2 \in \Lambda(n)$, Theorem 1.1 of \cite{zhou2018hormander} gives an efficient way to compute the H\"ormander index $s(\lambda_1, \lambda_2; \kappa_1, \kappa_2)$ by
\[
s(\lambda_1, \lambda_2; \kappa_1, \kappa_2) = \iota(\lambda_1, \lambda_2, \kappa_2) - \iota(\lambda_1, \lambda_2, \kappa_1) = \iota(\lambda_1, \kappa_1, \kappa_2) - \iota(\lambda_2, \kappa_1, \kappa_2).
\]

Moreover, the triple index is symplectically invariant: for \(\alpha, \beta, \kappa \in \Lambda(n)\) and \(\phi \in \mathrm{Sp}(2n, \mathbb{R})\),
\[
\iota(\phi\alpha, \phi\beta, \phi\kappa) = \iota(\alpha, \beta, \kappa).
\]
\hfill\newline
\noindent{\bf Acknowledgement.}
The authors are partially supported by the Taishan Scholars Climbing Program of Shandong Province (Grant number: TSPD20240802), the National Natural Science
Foundation of China (Grant number: 12371192), the Young Taishan Scholars Program of Shandong Province (Grant number: tsqn202312055), and the Qilu Young Scholar Program of Shandong University. The authors are grateful to the School of Mathematics at Shandong University
for its support.

\bibliographystyle{abbrv}
\bibliography{ref_singular}

\end{document}